\documentclass[12 pt]{article}%
\usepackage{amsmath, amsfonts, amsthm, color,latexsym}
\usepackage{amsmath, ulem}
\usepackage{amsfonts}
\usepackage{amssymb}
\usepackage{color, soul}
\usepackage{xcolor}
\usepackage{tikz-cd}
\usepackage[all]{xy}
\usepackage{graphicx}%
\providecommand{\U}[1]{\protect\rule{.1in}{.1in}}
\allowdisplaybreaks[4]
\newtheorem{theorem}{Theorem}[section]
\newtheorem{proposition}[theorem]{Proposition}
\newtheorem{corollary}[theorem]{Corollary}

\newtheorem{lemma}[theorem]{Lemma}
\newtheorem{final remark}[theorem]{Final Remark}

\allowdisplaybreaks[4]

\newcommand{\cvf}{\overset{\omega}{\rightarrow}}

\newcommand {\R}{\mathbb{R}}
\newcommand {\K} {\mathbb{K}}

\newcommand {\N} {\mathbb{N}}
\newcommand{\C}{\mathbb{C}}
\newcommand{\norma}[1]{\left \| #1 \right \|}
\newcommand{\conj}[2]{\left \{ {#1} \, : \, {#2} \right \}}

\begin{document}

\title{Schur properties in tensor products of Banach spaces and Banach lattices}
\author{Vinícius  Miranda}
\date{}
\maketitle

\begin{abstract}
Using the inductive limit method of Bourgain and Pisier, we construct a separable real Banach space $X_0$ with the Schur property such that $X_0\widehat{\otimes}_{\pi}X_0$ does not have the Schur property. By complexification, we obtain the same conclusion in the complex case, thereby settling a
longstanding open problem. In the Banach lattice setting, we prove that the positive Schur property is preserved under the Wittstock injective tensor product but need not be preserved under the Fremlin projective
tensor product.
\end{abstract}

\medskip
\noindent\textbf{Keywords:} Schur property; projective tensor product; positive Schur property; Fremlin tensor product.

\smallskip\noindent\textbf{2020 Mathematics Subject Classification:} 46B28, 46B42.

\section{Introduction}

We recall that a Banach space $X$ has the {\bf Schur property} if every weakly null sequence in $X$ converges in norm to $0$. The classical example of a Banach space with the Schur property is $\ell_1(\Gamma)$.
Further examples can be found in \cite{bourgaindelbaen, bourgainpisier, petitjean}.

The stability of the Schur property under projective tensor products has been a longstanding problem.  To the best of our knowledge, this question was first raised by González and Gutiérrez \cite[Remark~6]{gonzalezgutierrez}. 

In 1975, Lust \cite{lust} proved that the Schur property is preserved under injective tensor products of Banach spaces. Whether the same holds for projective tensor products has been a longstanding open problem. To the best of our knowledge, this question was first explicitly raised by Gonz\'alez and Guti\'errez \cite[Remark~6]{gonzalezgutierrez}. Subsequently, Botelho and Rueda \cite{botelhorueda} investigated the Schur property of symmetric projective tensor powers and extended Lust's theorem to a class of locally convex spaces. The question was explicitly posed again by Botelho and Torres \cite[Open Question~1]{botelhotorres} in the context of hyper-ideals of multilinear operators. An affirmative answer was obtained by Garc\'ia-Lirola, Petitjean and Rueda Zoca \cite[Proposition~3.5]{garciapetitjeanrueda} in the real case when one of the factors is the Lipschitz-free space over a uniformly discrete metric space. More recently, Rodr\'iguez
\cite{rodriguez} obtained further sufficient conditions for the projective tensor product of two Banach spaces to have the Schur property.

The lattice counterpart of the Schur property is the {\bf positive Schur property}, meaning that every positive weakly null sequence is norm null. This property was introduced by Wnuk \cite{wnukglasgow,wnuksurv} and Räbiger \cite{rabiger}, and has been extensively studied by many authors. Recent developments can be found, e.g., in \cite{botelhobu, rodriguezPSP}. The stability of properties of Schur type under the Fremlin projective tensor product of Banach lattices has also attracted
some attention. In 2015, Tradacete \cite[Theorem 3]{tradacete} proved that the dual positive Schur property is preserved under the Fremlin projective tensor product. On the other hand, Botelho and Luiz \cite[Example 3.8]{botelholuiz} used Fremlin’s example \cite[Example~4C]{frem2} to show that the positive polynomial Schur property is not preserved under this tensor product. More recently, Botelho, Bu, Ji and Navoyan \cite{botelhobu} obtained characterizations of the positive Schur property for Fremlin projective tensor products of Banach lattices.

In view of these results and the classical problem discussed above, it is natural to investigate the stability of the positive Schur property under both the Wittstock injective and the Fremlin projective tensor products of Banach lattices. In Proposition \ref{propinj}, we establish a lattice analogue
of Lust's theorem by providing an affirmative answer in the injective case. Our first main result, stated below, shows that the positive Schur property need not be preserved in the projective case, even when the two factors coincide.

\begin{theorem}    \label{teoreticulado} There exists a separable Banach lattice $E_0$ with the positive Schur property such that $E_0 \widehat{\otimes}_{|\pi|} E_0$ does not have the positive Schur property.
\end{theorem}

The proof of Theorem \ref{teoreticulado} will be given in Section \ref{secret}. More precisely, we show that one can take $E_0$ to be the Lorentz space $L_{2,1}[0,1]$ (see \cite[Chapter 6]{castillorafeiro} or \cite[Definition 2.b.8]{lindenstrauss}).  Since $L_{2,1}[0,1]$ does not have the Schur property, this example does not settle the original problem. To obtain a counterexample in the classical setting, we employ an inductive limit construction inspired by the work of Bourgain and Pisier \cite{bourgainpisier}, which leads to our second main result.

\begin{theorem} \label{teoeesp}
    There exists a separable real Banach space $X_0$ with the Schur property such that $X_0 \widehat{\otimes}_{\pi} X_0$ does not have the Schur property.
\end{theorem}

The proof of Theorem~\ref{teoeesp} will be given in
Section~\ref{secesp}. We then use Bochnak complexification to obtain the same conclusion over the complex field.  Finally, we apply this result to settle a conjecture of Botelho and Torres \cite[Open Question~2]{botelhotorres} on multilinearly sequentially continuous operators.

Before proceeding, we introduce some definitions and notation. We write $\N=\{1,2,\ldots\}$ and use $\K$ to denote either $\R$ or $\C$. Throughout this paper, $X$, $Y$ and $Z$ denote Banach spaces, whereas $E$, $F$ and $G$ denote Banach lattices. We denote by $B_X$, $S_X$ and $X^*$ the closed unit ball, the unit sphere and the topological dual of $X$, respectively. The positive cone of $E$ is denoted by $E^+$.  We denote by $X\otimes Y$ the algebraic tensor product of $X$.  The {\bf injective tensor norm} and the {\bf projective tensor product} are, respectively, 
$$ \norma{u}_{\varepsilon} = \sup \conj{\left | \sum_{j=1}^n x^*(x_j) y^*(y_j) \right |}{u = \sum_{j=1}^k x_j \otimes y_j, \, x^* \in B_{X^*}, \, y^* \in B_{Y^*}} $$
and
$$ \norma{u}_{\pi} = \inf \conj{\sum_{j=1}^k \norma{x_j} \cdot \norma{y_j}}{u = \sum_{j=1}^k x_j \otimes y_j}. $$
The {\bf injective tensor product} and the {\bf projective tensor product} of $X$ and $Y$, denoted by $X\widehat{\otimes}_{\varepsilon}Y$ and $X \widehat{\otimes}_{\pi} Y$, are the completions of $X \otimes Y$ with respect to $\norma{\cdot}_{\varepsilon}$ and $\norma{\cdot}_{\pi}$, respectively. Recall that $\norma{\cdot}_{\varepsilon} \leq\norma{\cdot}_{\pi}$. Moreover,  for every continuous bilinear operator $A: X \times Y \to Z$,
there exists a unique bounded linear operator
$A^\otimes: X \widehat{\otimes}_{\pi} Y \to Z$ with $\norma{A^\otimes} = \norma{A}$ such that
$A^\otimes(x \otimes y) = A(x,y)$
for all $x \in X$ and $y \in Y$.

A bounded linear operator $T: E \to F$ is said to be {\bf positive} if $Tx \geq 0$ for every $x \in E^+$. In this case, we write $T \geq 0$. For every $u=\sum_{j=1}^k x_j\otimes y_j\in E\otimes F$,
let $T_u:E^*\to F$ be the bounded linear operator defined by $T_u(x^*)=\sum_{j=1}^k x^*(x_j)y_j$ for every $x^*\in E^*$. Notice that $\norma{T_u}=\norma{u}_{\varepsilon}$.
The {\bf projective cone} and the {\bf injective cone}
on $E\otimes F$ are defined, respectively, by
$$ C_p:=\conj{\sum_{j=1}^k x_j\otimes y_j}
{k\in\N,\,x_j\in E^+,\,y_j\in F^+}
\quad\text{and}\quad
C_i:=\conj{u\in E\otimes F}{T_u\geq 0}. $$
For every $u=\sum_{j=1}^k x_j\otimes y_j\in X\otimes Y$,
let $T_u:X^*\to Y$ be the bounded linear operator defined by $ T_u(x^*)=\sum_{j=1}^k x^*(x_j)y_j $
for every $x^*\in X^*$. Clearly, $C_p\subseteq C_i$. The {\bf positive injective tensor product} of $E$ and $F$, also known as the {\bf Wittstock injective tensor product}, denoted by $E\check{\otimes}_{|\varepsilon|} F$, is the completion of the algebraic tensor product $E\otimes F$ with respect to the {\bf positive injective tensor norm}, defined by
$$ \norma{u}_{|\varepsilon|}:=
\inf\conj{\norma{T_v}}{v\in C_i,\, v\pm u\in C_i}. $$
Notice that $\norma{u}_{\varepsilon}\leq\norma{u}_{|\varepsilon|}$
for every $u\in E\otimes F$. 

Next, let $E\overline{\otimes}F$ denote the Archimedean vector lattice tensor product of $E$ and $F$ introduced by Fremlin \cite{frem1}. The {\bf positive projective tensor product} of $E$ and $F$, also known as the {\bf Fremlin projective tensor product}, denoted by $E \widehat{\otimes}_{|\pi|} F$, is the completion of the vector lattice tensor product $E \overline{\otimes} F$ with respect to the {\bf positive projective tensor norm}, defined by
$$ \norma{u}_{|\pi|} =
\inf \conj{\sum_{j=1}^k \norma{x_j} \norma{y_j}}
{|u| \leq \sum_{j=1}^k x_j \otimes y_j, \,
x_j \in E^+, \, y_j \in F^+}. $$
A bilinear operator $A: E \times F \to G$ is said to be {\bf positive} if $A(x,y) \geq 0$ for all $x \in E^+$ and $y \in F^+$. For every positive bilinear operator $A: E \times F \to G$, there exists a unique positive linear operator $A^\otimes: E \widehat{\otimes}_{|\pi|} F \to G$ such that
$A^\otimes(x \otimes y) = A(x,y)$
for all $x \in E$ and $y \in F$. Moreover,
$\norma{A^\otimes} = \norma{A}$.  Recall that $E\overline{\otimes}F$ can be identified with a norm-dense Riesz subspace of both
$E\widehat{\otimes}_{|\pi|}F$ and
$E\check{\otimes}_{|\varepsilon|}F$. It follows from \cite[Corollary~1B(b)]{frem2} that $C_p$ is norm dense in the positive cones of both tensor products.

We refer the reader to \cite{fabian} for background on Banach spaces, to \cite{aliprantis, meyer} for Banach lattice theory, to \cite{ryan} for tensor products of Banach spaces, and to \cite{bubuskessurvey, frem1, frem2, meyer} for tensor products of Banach lattices.

\section{The Banach lattice setting} \label{secret}

We begin this section by showing that the classical result of Lust \cite{lust} (see also \cite[Proposition~4.1]{botelhorueda}) on the stability of the Schur property under injective tensor products admits a natural counterpart in the setting of
Banach lattices.

\begin{proposition}\label{propinj}
If $E$ and $F$ have the positive Schur property, then the Wittstock injective tensor product $E\check{\otimes}_{|\varepsilon|}F$ has the positive Schur property.
\end{proposition}

\begin{proof}
Let $(u_n)_n$ be a positive weakly null sequence in $E\check{\otimes}_{|\varepsilon|} F$.  Since the projective cone $C_p$ is norm dense in the positive cone of $E\check{\otimes}_{|\varepsilon|}F$ (see \cite[Corollary~1B(b)]{frem2}), there exists a sequence
$(v_n)_n\subseteq C_p\subseteq C_i$ such that
$\norma{u_n-v_n}_{|\varepsilon|}<1/n$ for every $n\in\N$. Thus, for each $n \in \N$, since $v_n\in C_p$, we may write $v_n=\sum_{j=1}^{k_n}x_{n,j}\otimes y_{n,j}$, where $x_{n,j}\in E^+$ and $y_{n,j}\in F^+$ for every $j=1,\ldots,k_n$. Let $J_E:E\to E^{**}$ denote the canonical embedding. Let us see that $\norma{T^*_{v_n}y^*} \to 0$ for every $y^*\in (F^*)^+$. First, notice that $$ T_{v_n}^*y^*=
J_E\left(\sum_{j=1}^{k_n}y^*(y_{n,j})x_{n,j}\right)
\in J_E(E^+)\subseteq (E^{**})^+.  $$
Moreover, for every $x^* \in E^*$, $x^* \otimes y^*$ defines a continuous linear functional on 
$E\check{\otimes}_{|\varepsilon|}F$, so 
$$ x^*(J_E^{-1}(T_{v_n}^*y^*))
=T_{v_n}^*y^*(x^*)=y^*(T_{v_n}x^*)
=(x^*\otimes y^*)(v_n)\longrightarrow 0 $$
as $(v_n)_n$ is a weakly null sequence.
Thus, $(J_E^{-1}(T_{v_n}^*y^*))_n$ is a positive weakly null sequence in $E$, and since $E$ has the positive Schur property and $J_E$ is an isometry, we conclude that $\norma{T_{v_n}^*y^*}
=\norma{J_E^{-1}(T_{v_n}^*y^*)}\longrightarrow 0$, as claimed. On the other hand, since $v_n\in C_i$, we have
$$ \norma{v_n}_{|\varepsilon|}=\norma{T_{v_n}}
=\sup\conj{\norma{T_{v_n}x^*}}{x^*\in B_{E^*}^+}. $$
Since $T_{v_n}$ is weak$^*$-to-norm continuous and
$B_{E^*}^+$ is weak$^*$ compact, for each $n\in\N$, there
exists $x_n^*\in B_{E^*}^+$ such that
$\norma{v_n}_{|\varepsilon|}=\norma{T_{v_n}x_n^*}$. 
Hence,
$$ |y^*(T_{v_n}x_n^*)|\leq |y^*|(T_{v_n}x_n^*)
=T_{v_n}^*(|y^*|)(x_n^*)
\leq\norma{T_{v_n}^*(|y^*|)}\longrightarrow 0 $$
holds for every $y^* \in F^*$, which proves that 
$(T_{v_n}x_n^*)_n$ is a positive weakly null sequence in $F$. As $F$ has the positive Schur property, 
$\norma{v_n}_{|\varepsilon|}=\norma{T_{v_n}x_n^*}\longrightarrow 0$. Therefore
$$ \norma{u_n}_{|\varepsilon|} \leq \norma{u_n - v_n}_{|\varepsilon|} + \norma{v_n}_{|\varepsilon|} \longrightarrow 0, $$
completing the proof.
\end{proof}

The situation is quite different for the Fremlin projective tensor product. To prove Theorem \ref{teoreticulado}, we shall
make use of a particular Lorentz function space. Let $W: (0,1] \to (0,\infty)$ be a continuous non-increasing function satisfying $\displaystyle \lim_{t \to 0^+} W(t) = \infty$ and 
$\displaystyle  \int_0^1 W(t) \, dt = 1. $
The {\bf Lorentz function space} $L_{W,1}[0,1]$ consists of all equivalence classes of real-valued measurable functions $f$ on $[0,1]$ such that
$$ \norma{f}_{W,1} := \int_0^1 f^*(t) W(t) \, dt < \infty, $$
where $f^*$ denotes the decreasing rearrangement of $|f|$ (see, e.g., \cite[Section 2.a]{lindenstrauss}). 
Equipped with this norm and the pointwise order almost everywhere, $L_{W,1}[0,1]$ is a Banach lattice
(see, e.g., \cite[Section~2.a]{lindenstrauss}).
Moreover, $L_{W,1}[0,1]$ has the positive Schur property but fails to have the Schur property
(see \cite[p.~19]{wnuksurv} and
\cite[pp.~578--579]{maligranda}).

\begin{proof}[Proof of Theorem \ref{teoreticulado}]  Let $W(t) = \dfrac{1}{2\sqrt{t}}, 0 < t \leq 1$, and set $E_0=L_{W,1}[0,1]$. Notice that $E_0 = L_{2,1}[0,1]$ in the sense of \cite[Definition 2.b.8]{lindenstrauss}. By \cite[Proposition 2.b.9]{lindenstrauss}, we have
$\norma{f}_{L_2[0,1]} \leq \norma{f}_{W,1}$ for every $f \in E_0$. Since Lebesgue measure on $[0,1]$ satisfies the separability
condition in \cite[Definition 6.20]{castillorafeiro},
$E_0=L_{2,1}[0,1]$ is separable by
\cite[Theorem 6.21]{castillorafeiro}.

We will construct a positive normalized weakly null sequence $(u_n)_{n=1}^{\infty}$ in $E_0\widehat{\otimes}_{|\pi|}E_0$, showing that this tensor product fails the positive Schur property. For each integer $n\geq0$ and each $k\in\{0,\ldots,2^n-1\}$, let $I_{n,k}=[k2^{-n},(k+1)2^{-n}).$ For every $n\geq1$, define
$$ u_n:=
    \sum_{k=0}^{2^{n-1}-1}
    \left(
        \chi_{I_{n,2k}}\otimes\chi_{I_{n,2k+1}}
        +
        \chi_{I_{n,2k+1}}\otimes\chi_{I_{n,2k}}
    \right).$$
Since each summand is positive, we have $u_n\geq0$ for every $n$. Also, for each $N \in \N$, we have $\displaystyle 0 \leq \sum_{n=1}^N u_n \leq \chi_{[0,1)} \otimes \chi_{[0,1)} := v$. Indeed, set $D_n=\sum_{k=0}^{2^n-1}
\chi_{I_{n,k}}\otimes\chi_{I_{n,k}}$ for $n\geq 0$.
Since $\chi_{I_{n-1,k}}=\chi_{I_{n,2k}}+\chi_{I_{n,2k+1}}$,
it follows from bilinearity that $D_{n-1}=D_n+u_n$ for every $n\geq 1$. Hence $\sum_{n=1}^N u_n=D_0-D_N=v-D_N\leq v$. We illustrate this inequality for $N=2$:
since 
\begin{align*}
    u_1 & =
\chi_{[0,\frac12)}\otimes\chi_{[\frac12,1)}
+
\chi_{[\frac12,1)}\otimes\chi_{[0,\frac12)} \\
& = \chi_{[0,\frac{1}{4})} \otimes\chi_{[\frac12,1)} + \chi_{[\frac{1}{4}, 1/2)} \otimes\chi_{[\frac12,1)} + \chi_{[\frac{1}{2}, \frac{3}{4})} \otimes\chi_{[0,\frac{1}{2})} + \chi_{[\frac{3}{4}, 1)} \otimes\chi_{[0,\frac{1}{2})}
\end{align*}
and
$$u_2=
\chi_{[0,\frac14)}\otimes\chi_{[\frac14,\frac12)}
+
\chi_{[\frac14,\frac12)}\otimes\chi_{[0,\frac14)}
+
\chi_{[\frac12,\frac34)}\otimes\chi_{[\frac34,1)}
+
\chi_{[\frac34,1)}\otimes\chi_{[\frac12,\frac34)},$$
we have
\begin{align*}
0 \leq u_1+u_2
& =
\chi_{[0,\frac14)}\otimes
\left(\chi_{[\frac12,1)}+\chi_{[\frac14,\frac12)}\right)
+
\chi_{[\frac14,\frac12)}\otimes
\left(\chi_{[\frac12,1)}+\chi_{[0,\frac14)}\right)
\\
& +
\chi_{[\frac12,\frac34)}\otimes
\left(\chi_{[0,\frac12)}+\chi_{[\frac34,1)}\right) +
\chi_{[\frac34,1)}\otimes
\left(\chi_{[0,\frac12)}+\chi_{[\frac12,\frac34)}\right)
\\
& \leq 
\chi_{[0,\frac14)}\otimes\chi_{[0,1)}
+
\chi_{[\frac14,\frac12)}\otimes\chi_{[0,1)} + 
\chi_{[\frac12,\frac34)}\otimes\chi_{[0,1)}
+
\chi_{[\frac34,1)}\otimes\chi_{[0,1)}
\\
& =
\left(
\chi_{[0,\frac14)}
+\chi_{[\frac14,\frac12)}
+\chi_{[\frac12,\frac34)}
+\chi_{[\frac34,1)}
\right)\otimes\chi_{[0,1)}
= \chi_{[0,1)}\otimes\chi_{[0,1)}=v.
\end{align*}
Thus, for every $\varphi \in
(E_0 \widehat{\otimes}_{|\pi|} E_0)^*$ and every $N \in \N$,  $\displaystyle \sum_{n=1}^N |\varphi(u_n)|
\leq |\varphi|\left(\sum_{n=1}^N u_n\right)
\leq |\varphi|(v)$.   It follows that $\sum_{n=1}^{\infty} |\varphi(u_n)| < \infty$
and, consequently, $\varphi(u_n) \to 0$. Hence $u_n \cvf 0$ in $E_0 \widehat{\otimes}_{|\pi|} E_0$.
Moreover, since $0\leq u_n\leq v$ and $(\chi_{[0,1)})^* = 1$ almost everywhere, we get
$$ \norma{u_n}_{|\pi|} \leq \norma{v}_{|\pi|}
= \norma{\chi_{[0,1)}}_{W,1}^2 = \left(\int_0^1 \frac{1}{2\sqrt{t}} \, dt\right)^2 = 1 $$
for every $n \in \N$.

It remains to show that $\norma{u_n}_{|\pi|} \geq 1$ for every $n \in \N$. To this end, fix $n \in \N$ and define the positive bilinear form $A_n: E_0 \times E_0 \to \R$ by
$$ A_n(f,g) = 2^n \sum_{k=0}^{2^{n-1}-1} \left [  \int_{I_{n,2k}} f(t) \,dt \cdot \int_{I_{n,2k +1}} g(t) \,dt + \int_{I_{n,2k+1}} f(t) \,dt \cdot \int_{I_{n,2k}} g(t) \,dt  \right ]. $$
Applying the Cauchy–Schwarz and Hölder inequalities, we have
\begin{align*}
    |A_n(f,g)| & \leq 2^n\sum_{k=0}^{2^{n-1}-1} \left | \int_{I_{n,2k}} f(t) \,dt \cdot \int_{I_{n,2k +1}} g(t) \,dt + \int_{I_{n,2k+1}} f(t) \,dt \cdot \int_{I_{n,2k}} g(t) \,dt \right | \\
    & \leq 2^n \left ( \sum_{i=0}^{2^{n} - 1 } \left | \int_{I_{n,i}} f(t) \, dt \right |^2 \right )^{1/2} \left ( \sum_{j=0}^{2^{n} - 1 } \left | \int_{I_{n,j}} g(t) \, dt \right |^2 \right )^{1/2}  \\
    & \leq 2^n \left ( \sum_{i=0}^{2^{n} - 1} \left ( \int_{I_{n,i}} |f(t)| \cdot 1 \,  dt \right )^2  \right )^{1/2} \left ( \sum_{j=0}^{2^{n} - 1} \left ( \int_{I_{n,j}} |g(t)| \cdot 1 \,  dt \right )^2  \right )^{1/2} \\
    & \leq 2^n  \left ( \sum_{i=0}^{2^{n} - 1} \left ( \int_{I_{n,i}} |f(t)|^2 \,  dt \right ) \left ( \int_{I_{n,i}}  dt \right ) \right )^{1/2}  \left ( \sum_{j=0}^{2^{n} - 1} \left ( \int_{I_{n,j}} |g(t)|^2 \,  dt \right ) \left ( \int_{I_{n,j}}  dt \right ) \right )^{1/2} \\
    & = 2^n \left ( \sum_{i=0}^{2^{n} - 1} 2^{-n} \int_{I_{n,i}} |f(t)|^2 \, dt \right )^{1/2} \left ( \sum_{j=0}^{2^{n} - 1} 2^{-n} \int_{I_{n,j}} |g(t)|^2 \, dt \right )^{1/2} \\
    & = \left ( \int_{[0,1)} |f(t)|^2 \, dt \right )^{1/2}  \left ( \int_{[0,1)} |g(t)|^2 \, dt \right )^{1/2} = \norma{f}_{L_2[0,1]} \cdot \norma{g}_{L_2[0,1]} \leq \norma{f}_{W,1} \cdot \norma{g}_{W,1}
\end{align*}
for all $f,g \in E_0$, proving that $\norma{A_n} \leq 1$. Since the intervals $I_{n,i}$ are pairwise disjoint for fixed $n$ and each has measure $2^{-n}$, we have
\begin{align*}
   \norma{u_n}_{|\pi|} & \geq |A_n^\otimes (u_n)|  = \left | \sum_{k=0}^{2^{n-1} - 1} \left [A_n(\chi_{I_{n,2k}}, \chi_{I_{n,2k+1}}) + A_n(\chi_{I_{n,2k+1}}, \chi_{I_{n,2k}}) \right ]  \right | \\ & = \sum_{k=0}^{2^{n-1} - 1} (2^{-n} + 2^{-n}) = 1.
\end{align*}
Hence $\norma{u_n}_{|\pi|}=1$ for every $n \in \N$, and we are done.
\end{proof}

\section{The Banach space setting} \label{secesp}

In this section, we construct a separable real Banach space $X_0$ with the Schur property such that $X_0\widehat{\otimes}_{\pi} X_0$ does not have the Schur property. Our construction is based on the inductive limit method of Bourgain and Pisier \cite{bourgainpisier}.

We begin by recalling the construction of an inductive limit of Banach spaces. Let $(E_n)_{n}$ be a sequence of Banach spaces and, for each $n\in \N$, let $j_n:E_n\to E_{n+1}$ be a linear isometric embedding. Following \cite[p.~110]{bourgainpisier}, consider the vector space of sequences $(x_n)_{n}\in\prod_{n\in \N}E_n$ that satisfy $x_{n+1}=j_n(x_n)$ for all sufficiently large $n$. Since the maps $j_n$ are isometries, the sequence $(\norma{x_n})_{n}$ is eventually constant. Its limit defines a seminorm on this vector space, whose kernel consists of the sequences that are eventually zero. Let $\mathcal{X}$ be the normed space obtained by taking the quotient by this kernel. The completion $X$ of $\mathcal{X}$ is called the inductive limit of $(E_n,j_n)$. For each $n\in\N$, let $J_n\colon E_n\to X$ denote the canonical isometric embedding given by
$J_n(x)=(0,\dots,0,x,j_n(x),j_{n+1}(j_n(x)),\dots)$,
where $x$ occupies the $n$th position. Clearly,
$J_{n+1}\circ j_n=J_n$ for every $n\in\N$. In particular, $(J_n(E_n))_n$ is an increasing sequence of subspaces of $X$ whose union is dense in $X$. We record the following universal property of $X$ (see \cite[Proposition~2]{vanluijk} for a more general formulation) and include a short proof for the for the
sake of completeness. Suppose that $Y$ is a Banach space and that $(T_n)_n$ is a sequence of contractions $T_n\colon E_n\to Y$ satisfying
$ T_{n+1}\circ j_n=T_n$ for every $n\in\N$. Then there exists a unique contraction
$T\colon X\to Y$ such that $T\circ J_n=T_n$ for every $n\in\N$. Indeed, consider the mapping
$ T\colon\bigcup_{n=1}^\infty J_n(E_n)\longrightarrow Y$ given by $T(J_n(x))=T_n(x)$ for every $n\in\N$ and
every $x\in E_n$. To see that $T$ is well defined, suppose that $J_n(x)=J_m(y)$ for some $n<m$, $x\in E_n$ and $y\in E_m$.  Since $J_{k+1}\circ j_k=J_k$ for every $k\in\N$, we have
\begin{align*}
J_m(y)&=J_n(x) =J_{n+1}(j_n(x)) =J_{n+2}(j_{n+1}(j_n(x)))=\cdots=J_m((j_{m-1}\circ\cdots\circ j_n)(x)).
\end{align*}
As $J_m$ is injective, $y=(j_{m-1}\circ\cdots\circ j_n)(x)$. Thus, since
$T_{k+1}\circ j_k=T_k$ for every $k\in\N$, it follows that $T_m(y) = T_m((j_{m-1}\circ\cdots\circ j_n)(x)) = \cdots = T_n(x)$.
Moreover, since $(J_n(E_n))_n$ is an increasing sequence of subspaces of $X$ and the restriction of $T$ to each $J_n(E_n)$ is linear, it follows that $T$ is linear.
For every $n\in\N$ and every $x\in E_n$, we have
$$ \norma{T(J_n(x))}=\norma{T_n(x)}
\leq\norma{x}=\norma{J_n(x)}.$$
Therefore, $T$ is a contraction, and by the density of $\bigcup_{n=1}^\infty J_n(E_n)$ in $X$, it extends uniquely to a contraction from $X$ into $Y$, as desired.

Our strategy for proving Theorem~\ref{teoeesp} is to choose finite-dimensional spaces and isometric embeddings
satisfying the hypotheses of \cite[Theorem~1.6]{bourgainpisier}, so that their inductive limit $X_0$ has the Schur property. At the same time, we shall arrange that $X_0\widehat{\otimes}_{\pi}X_0$ contains a normalized weakly null sequence $(u_n)_{n\geq 1}$. The universal property established above will be used to show that $\norma{u_n}=1$
for every $n\in\N$. To this end, we first recall the notion of an $\eta$-admissible embedding, introduced by Bourgain and Pisier \cite[p.~114]{bourgainpisier}. The idea behind this notion can be understood in terms of an operator extension problem. Let $0\leq\eta<1$, let $B$ and $E$ be Banach spaces, and let $S$ be a closed subspace of $B$. Given a bounded linear operator $u\colon S\to E$ with $\norma{u}\leq\eta$, one cannot in general extend $u$ to a bounded linear operator from $B$ into $E$. However, by enlarging the codomain, one can find a Banach space $E_1$, an isometric embedding $j\colon E\to E_1$ and a bounded linear operator $\widetilde{u}\colon B\to E_1$ with $\norma{\widetilde{u}}\leq 1$ such that $\widetilde{u}|_S=j\circ u$. A natural way to achieve this is to identify the vectors $(s,0)$ and $(0,u(s))$ in $B\oplus_1 E$ for every $s\in S$. To this end, set
$$ N_u=\{(s,-u(s)):s\in S\}\subseteq B\oplus_1 E, $$
and define the canonical maps into $(B\oplus_1 E)/N_u$ by
$$ i_B(b)=(b,0)+N_u
\qquad\text{and}\qquad
i_E(e)=(0,e)+N_u. $$
Observe that $i_E$ is an isometric embedding, $\norma{i_B}\leq 1$ and $i_B|_S=i_E\circ u$. Thus, the quotient space $(B\oplus_1 E)/N_u$, together with the canonical maps $i_E$ and $i_B$, provides a solution to the extension problem described above. 

This construction leads to the following notion of admissibility.
Following \cite[Definition 2.3]{lopezabad}, given a Banach
space $E_1$, an isometric embedding $j\colon E\to E_1$ and
a bounded linear operator $\widetilde{u}\colon B\to E_1$,
we say that the diagram
$$
\begin{array}{ccc}
B & \xrightarrow{\ \widetilde{u}\ } & E_1 \\[4pt]
\rotatebox[origin=c]{90}{\scalebox{1.6}[1]{$\hookrightarrow$}}
  & & \Big\uparrow\,{\scriptstyle j} \\[4pt]
S & \xrightarrow{\ u\ } & E
\end{array}
$$
is \textbf{$\eta$-admissible} if there exists a surjective linear isometry $T\colon (B\oplus_1 E)/N_u\longrightarrow E_1$ such that $\widetilde{u}=T\circ i_B$ and $j=T\circ i_E$. An isometric embedding $j\colon E\to E_1$ is called
\textbf{$\eta$-admissible} if it occurs as the right-hand vertical map in an $\eta$-admissible diagram.
A simple example of an admissible embedding, which will be used in the proof of Theorem~\ref{teoeesp}, is the canonical inclusion
$$j:E\longrightarrow E\oplus_1 F,\qquad j(x)=(x,0),$$
where $E$ and $F$ are arbitrary Banach spaces. Indeed, taking $B=F$, $S=\{0\}$ and letting $u:S\to E$ be the zero operator, we have $N_u=\{(0,0)\}$. The map
$$ T:(B\oplus_1 E)/N_u\longrightarrow E\oplus_1 F,
\qquad T((y,x)+N_u)=(x,y), $$
is a surjective linear isometry satisfying $T\circ i_E=j$ and $T\circ i_B=\widetilde{u}$, where
$\widetilde{u}(y)=(0,y)$. Thus, $j$ is $0$-admissible and, consequently, $\eta$-admissible for every $0\leq\eta<1$.

For each integer $n\geq0$, we set $d_n=2^n$ and consider the real Hadamard matrix $H_n=(h_{ij}^{(n)})_{i,j=1}^{d_n}$ defined recursively by
$$ H_0=(1) \quad \text{and} \quad
H_{n+1}=\begin{pmatrix}
H_n & H_n\\
H_n & -H_n
\end{pmatrix}
\quad \text{for all } n\geq 0. $$
Thus, $H_n = (h_{ij}^{(n)})_{i,j=1}^{d_n}$ has entries in $\{1,-1\}$ and $H_n^T H_n = d_n {\rm Id}_{d_n}$, where $H_n^T$ denotes the transpose of $H_n$ and ${\rm Id}_{d_n}$ denotes the identity matrix of order $d_n$. Equivalently, 
$\displaystyle \sum_{i=1}^{d_n} h_{ij}^{(n)} h_{ik}^{(n)} = d_n \delta_{jk}$ for all $j,k = 1, \dots, d_n$. Unless otherwise stated, all Banach spaces considered in this
section are real. For every $n\in\N$ and $1\leq p\leq\infty$, we denote by $\ell_p^n$ the space $\R^n$ endowed with the usual $\ell_p$-norm.
Define $G_0=\{0\}$ and
 $ \displaystyle G_m=\ell_\infty \left(\bigoplus_{n=1}^m\ell_1^{d_n}\right)$ for every $m \in \N$. 
Write $e_{n,i}$ for the $i$th unit vector of the $n$th block and
identify $G_m$ with the first $m$ blocks of $G_{m+1}$.

\begin{lemma}\label{lema1}
There exists a universal constant $C>0$ with the following property: For every $m \in \N$, every finite-dimensional real Banach space $E$, every linear contraction $Q: E \to G_m$, and every family of vectors $x_{n,1}, \dots, x_{n, d_n} \in B_E$ with $1 \leq n \leq m$ satisfying $Qx_{n,i}=e_{n,i}$, there exist a finite-dimensional real Banach space $W$, a $\frac{1}{2}$-admissable linear isometric embedding $j_W: E \to W$, and a linear contraction $Q_W: W \to G_m$ such that $Q_W j_W = Q$ and 
 $$ \left \| \sum_{n=1}^m a_n (j_W \otimes j_W) u_n \right \|_{W \widehat{\otimes}_{\pi} W} \leq C \left ( \sum_{n=1}^m |a_n|^2 \right )^{1/2} $$
    for all $a_1, \dots, a_m \in \R$, where 
$\displaystyle u_n=\frac{1}{d_n^2}
\sum_{i,j=1}^{d_n}h_{ij}^{(n)}x_{n,i}\otimes x_{n,j}$ for every $n = 1, \dots, m.$ Moreover, 
$\|(j_W\otimes j_W)u_n\|_{W\widehat{\otimes}_{\pi}W}=1$ holds for every $1 \leq n \leq m$.
\end{lemma}

\begin{proof}
Fix $m\in\N$. Let $E$ be a finite-dimensional real Banach space, let $Q\colon E\to G_m$ be a linear contraction,
and let $x_{n,1},\dots,x_{n,d_n}\in B_E$, $1\leq n\leq m$,
satisfying
$ Qx_{n,i}=e_{n,i}$ for every $n = 1, \dots, m$ and every $i = 1 , \dots, d_n$.

For each $\varphi \in B_{E^*}$, set $U_{\varphi} = \conj{x \in S_E}{|\varphi(x)| > 1/2}$. Thus, $U_\varphi$ is an open subset of $S_E$, and by the Hahn-Banach theorem $(U_{\varphi})_{\varphi \in B_{E^*}}$ covers $S_E$. Since $S_E$ is compact, there are $\varphi_1, \dots, \varphi_N \in B_{E^*}$ such that $S_E \subset U_{\varphi_1} \cup \cdots \cup  U_{\varphi_N}$. Therefore, 
$$ \frac{1}{2} \norma{x} \leq \max_{1\leq j \leq N} |\varphi_j(x)| \leq \norma{x} $$
holds for every $x \in E$. 
Defining $J: E \to \ell_\infty^N$ by $Jx = (\varphi_1(x), \dots, \varphi_N(x))$, and $h: E \to \ell_\infty^N\oplus_\infty G_m$ by 
$ h(x) = (Jx, Qx)$, we have
$$ \frac{1}{2} \norma{x} \leq \norma{Jx}_\infty
\leq 
\max\{ \norma{Jx}_\infty, \norma{Qx} \} \leq \norma{x} $$
for every $x \in E$. 
Fix $a_1, \dots, a_m \in \R$ and set $u = \displaystyle \sum_{n=1}^m a_n u_n$. We first show that 
$$ \norma{(h \otimes h) u}_\pi \leq (K_G + 2 \sqrt{2} + 1) \left ( \sum_{n=1}^m |a_n|^2 \right )^{1/2},  $$
where $K_G$ denotes the real Grothendieck constant (see, e.g., \cite[Theorem 1.14]{diestelbook}). Indeed, letting $i_1: \ell_\infty^N \to \ell_\infty^N \oplus_\infty G_m$ and $i_2: G_m \to \ell_\infty^N \oplus_\infty G_m$ be the canonical embeddings, we have $h = i_1 \circ J + i_2 \circ Q$, and so
\begin{align*}
    (h\otimes h)u
    &= (i_1\otimes i_1)(J\otimes J)u
       +(i_1\otimes i_2)(J\otimes Q)u\\
    &\quad +(i_2\otimes i_1)(Q\otimes J)u
       +(i_2\otimes i_2)(Q\otimes Q)u.
\end{align*}
Since $i_r\otimes i_s$, with $i,r \in \{1,2\}$, is contractive by
\cite[Proposition 2.3]{ryan}, we obtain
\begin{align*}
    \|(h\otimes h)u\|_\pi
    &\leq \|(J\otimes J)u\|_\pi + \|(J\otimes Q)u\|_\pi + \|(Q\otimes J)u\|_\pi + \|(Q\otimes Q)u\|_\pi.
\end{align*}
We estimate these four terms above. First, 
identifying $\ell_\infty^N$ with $C(\{1,\dots, N\})$, we obtain
\begin{align*}
    \norma{(J \otimes J) u_n}_{\pi}    & = \left \| \frac{1}{d_n^2} \sum_{i,j=1}^{d_n} h_{ij}^{(n)} Jx_{n,i} \otimes Jx_{n,j} \right \|_\pi = \left \| \sum_{i=1}^{d_n} J x_{n,i} \otimes \left ( \frac{1}{d_n^2} \sum_{j=1}^{d_n} h_{ij}^{(n)} Jx_{n,j} \right ) \right \|_\pi \\
    & = \sup_{\norma{\varphi}\leq 1} \left | \sum_{i=1}^{d_n} \varphi\left (J x_{n,i} , \left ( \frac{1}{d_n^2} \sum_{j=1}^{d_n} h_{ij}^{(n)} Jx_{n,j} \right ) \right ) \right |  \\
    & \leq K_G \left \| \left ( \sum_{i=1}^{d_n} |J x_{n,i}|^2 \right )^{1/2} \right \|_\infty \cdot \left \| \left ( \sum_{i=1}^{d_n} \left | \frac{1}{d_n^2} \sum_{j=1}^{d_n} h_{ij}^{(n)} Jx_{n,j} \right |^2  \right )^{1/2} \right \|_\infty,
\end{align*}
where the supremum is taken over all bilinear forms $\varphi$ of norm at most one on $\ell_\infty^N\times\ell_\infty^N$, and the last inequality is Grothendieck’s inequality \cite[Theorem~2.3]{pisier2012}. Since $\norma{x_{n,i}}\leq 1$ for all $n$ and $i$, and $\left(\sum_{i=1}^{d_n}|Jx_{n,i}|^2\right)^{1/2} = \left (\left(\sum_{i=1}^{d_n}|\varphi_r(x_{n,i})|^2\right)^{1/2}\right )_{r=1}^N$, we have
$$  \left\|\left(\sum_{i=1}^{d_n}|Jx_{n,i}|^2\right)^{1/2}\right\|_\infty
=
\max_{1\leq r\leq N}
\left(\sum_{i=1}^{d_n}|\varphi_r(x_{n,i})|^2\right)^{1/2}
\leq d_n^{1/2}.$$
On the other hand, for every $r \in \{1,\dots, N\}$, we have
\begin{align*}
    \sum_{i=1}^{d_n} \left | \frac{1}{d_n^2} \sum_{j=1}^{d_n} h_{ij}^{(n)} Jx_{n,j}(r) \right |^2 & = \frac{1}{d_n^4}\sum_{i=1}^{d_n}
\left(\sum_{j=1}^{d_n}h_{ij}^{(n)}\varphi_r(x_{n,j})\right)
\left(\sum_{k=1}^{d_n}h_{ik}^{(n)}\varphi_r(x_{n,k})\right)\\
    & = \frac{1}{d_n^4}  \sum_{i=1}^{d_n} \sum_{j=1}^{d_n} \sum_{k=1}^{d_n} h_{ij}^{(n)} h_{ik}^{(n)} \varphi_r(x_{n,j}) \varphi_r(x_{n,k}) \\
    & = \frac{1}{d_n^4} \sum_{j=1}^{d_n} \sum_{k=1}^{d_n} \left ( \sum_{i=1}^{d_n} h_{ij}^{(n)} h_{ik}^{(n)} \right ) \varphi_r(x_{n,j}) \varphi_r(x_{n,k}) \\
    & = \frac{1}{d_n^4} \sum_{j=1}^{d_n} \sum_{k=1}^{d_n} d_n \delta_{jk}\varphi_r(x_{n,j}) \varphi_r(x_{n,k}) \\
    & = \frac{1}{d_n^3} \sum_{j=1}^{d_n} |\varphi_r(x_{n,j})|^2 \leq  \frac{1}{d_n^3} \sum_{j=1}^{d_n} 1 = \frac{1}{d_n^2}.
\end{align*}
Thus
$$ \left \|  \left( \sum_{i=1}^{d_n} \left | \frac{1}{d_n^2} \sum_{j=1}^{d_n} h_{ij}^{(n)} Jx_{n,j} \right |^2 \right )^{1/2}  \right \|_\infty = \max_{1 \leq r \leq N}  \left \|   \left( \sum_{i=1}^{d_n} \left | \frac{1}{d_n^2} \sum_{j=1}^{d_n} h_{ij}^{(n)} Jx_{n,j}(r) \right |^2 \right )^{1/2}  \right \| \leq \frac{1}{d_n}, $$
and consequently $ \norma{(J \otimes J) u_n}_{\pi} \leq K_G d_n^{-1/2}. $
Since $d_n = 2^n$, Cauchy-Schwartz inequality yields
\begin{align*}
    \norma{(J \otimes J) u}_\pi & \leq \sum_{n=1}^m |a_n| \norma{(J \otimes J) u_n}_\pi \leq K_G \sum_{n=1}^m |a_n| d_n^{-1/2} \\
    & \leq K_G \left ( \sum_{n=1}^m |a_n|^2 \right )^{1/2} \left ( \sum_{n=1}^m d_n^{-1} \right )^{1/2} \leq  K_G \left ( \sum_{n=1}^m |a_n|^2 \right )^{1/2}.
\end{align*}

To estimate the mixed components, let $A: \ell_\infty^N \times G_m \to \R$ be a continuous bilinear form with $\norma{A} \leq 1$, and let $T : G_m \to (\ell_\infty^N)^* = \ell_1^N$ be the corresponding 
bounded linear operator, that is $(Ty)(f) = A(f,y)$ for all $y \in G_m$ and $f \in \ell_\infty^N$. Then $\|T\|=\|A\|\leq 1$. For each $n = 1, \dots, m$, define $T_n : \ell_1^{d_n} \to (\ell_\infty^N)^* = \ell_1^N$ by 
$ T_n(z) = T(\iota_n z), $
where $\iota_n: \ell_1^{d_n} \to G_m$ is the canonical embedding into the $n$th summand of $G_m = \ell_\infty(\oplus_{n=1}^m \ell_1^{d_n})$.  Since $\ell_1^{d_n}$ is finite dimensional, there exists $z_n \in B_{\ell_1^{d_n}}$ with $\norma{T_nz_n}_1 = \norma{T_n}$.  Let $(r_n)_n$ be the Rademacher functions on $[0,1]$. Writing $T_nz_n(r)$ for the $r$th coordinate of $T_nz_n$, we obtain 
\begin{align*}
    \left ( \sum_{n=1}^m \norma{T_n}^2 \right )^{1/2} & = \left ( \sum_{n=1}^m \norma{T_n z_n}_1^2 \right )^{1/2} =   \left ( \sum_{n=1}^m  \left ( \sum_{r=1}^N |T_nz_n|(r) \right )^{2} \right )^{1/2} \\
    & = \left \| \left ( \sum_{r=1}^N |T_1z_1|(r), \cdots, \sum_{r=1}^N |T_mz_m|(r) \right ) \right \|_2 \\
    & \leq \sum_{r=1}^N \| (T_1z_1(r), \dots, T_m z_m (r)) \|_2 \\ &   = \sum_{r=1}^N \left ( \sum_{n=1}^m |T_nz_n(r)|^2 \right )^{1/2} \leq \sqrt{2} \sum_{r=1}^N \int_0^1 \left | \sum_{n=1}^m T_nz_n(r) \, r_n(t) \right | \, dt,
\end{align*}
where in the last inequality we used \cite[Theorem 1]{Szarek}. Moreover, since $\iota_n z_n$ belongs to the $n$th summand of $G_m$, for almost
every $t\in[0,1]$ we have
$$ \left \| \sum_{n=1}^m r_n(t) \iota_n z_n \right \|_{G_m} = \max_{1 \leq n \leq m } |r_n(t)| \norma{z_n}_1 \leq 1. $$
Using $T_nz_n=T(\iota_nz_n)$, we therefore obtain
\begin{align*}
 \left(\sum_{n=1}^m \|T_n\|^2\right)^{1/2}
 &\leq \sqrt{2}\int_0^1 \sum_{r=1}^N
       \left|\sum_{n=1}^m r_n(t)\,(T_nz_n)(r)\right|\,dt = \sqrt{2}\int_0^1
       \left\|T\left(\sum_{n=1}^m r_n(t)\,\iota_n z_n\right)
       \right\|_1\,dt \\
 &\leq \sqrt{2}\,\|T\|\int_0^1
       \left\|\sum_{n=1}^m r_n(t)\,\iota_n z_n\right\|_{G_m}\,dt
 \leq \sqrt{2}.
\end{align*}
Hence
\begin{align*}
    \left | A^\otimes \left ( \sum_{n=1}^m a_n (J \otimes Q) u_n \right ) \right | &\leq \sum_{n=1}^m |a_n|
    \left|\frac{1}{d_n^2}
        \sum_{i,j=1}^{d_n}
        h_{ij}^{(n)}A(Jx_{n,i},e_{n,j})
    \right|\\
    &= \sum_{n=1}^m |a_n|
    \left|\frac{1}{d_n^2}
        \sum_{i,j=1}^{d_n}
        h_{ij}^{(n)}(T_ne_j)(Jx_{n,i})
    \right|\\
    &\leq \sum_{n=1}^m \frac{|a_n|}{d_n^2}
        \sum_{i,j=1}^{d_n}
        \|T_ne_j\|\,\|Jx_{n,i}\|_\infty\\
    &\leq \sum_{n=1}^m \frac{|a_n|}{d_n^2}
        \sum_{i,j=1}^{d_n}\|T_n\| = \sum_{n=1}^m |a_n|\,\|T_n\|\\
    &\leq
        \left(\sum_{n=1}^m |a_n|^2\right)^{1/2}
        \left(\sum_{n=1}^m \|T_n\|^2\right)^{1/2} \leq \sqrt{2}
        \left(\sum_{n=1}^m |a_n|^2\right)^{1/2},
\end{align*}
where $e_j$ denotes the $j$th canonical unit vector
of $\ell_1^{d_n}$, so that $\iota_ne_j=e_{n,j}$. Taking the supremum over all such $A$, we obtain $\displaystyle \norma{(J \otimes Q) u}_\pi \leq \sqrt{2} \left(\sum_{n=1}^m |a_n|^2\right)^{1/2}. $
An analogous argument gives $\norma{(Q \otimes J) u}_\pi \leq \displaystyle \sqrt{2} \left(\sum_{n=1}^m |a_n|^2\right)^{1/2}.$

For the final term, let $A: G_m \times G_m \to \R$ be a continuous bilinear form with $\norma{A} \leq 1$. For each $n = 1, \dots, m$, define $A_n : \ell_1^{d_n} \times \ell_1^{d_n} \to \R$ by 
$ A_n(z,w) = A(\iota_n (z), \iota_n(w)), $
where $\iota_n: \ell_1^{d_n} \to G_m$ is again the canonical embedding into the $n$th summand of $G_m = \ell_\infty(\oplus_{n=1}^m \ell_1^{d_n})$.  Since $\ell_1^{d_n}$ is finite dimensional, there are $z_n, w_n \in B_{\ell_1^{d_n}}$ such that $A_n(z_n, w_n) = \norma{A_n}$. Since $\displaystyle \frac{1}{2^m}\sum_{(\varepsilon_1, \dots, \varepsilon_m)\in\{-1,1\}^m}
    \varepsilon_n\varepsilon_k=\delta_{nk}$ for all $1 \leq n,k \leq m$, we have
\begin{align*}
     \sum_{n=1}^m \norma{A_n} & = \sum_{n=1}^{m} \delta_{n,n} \, A_n(z_n, w_n) =  \displaystyle \sum_{n,k = 1}^m \left ( \frac{1}{2^m}\sum_{(\varepsilon_1, \dots, \varepsilon_m)\in\{-1,1\}^m}
    \varepsilon_n\varepsilon_k \right )  A(\iota_n z_n, \iota_k w_k) \\
    & = \frac{1}{2^m} \sum_{(\varepsilon_1, \dots, \varepsilon_m)\in\{-1,1\}^m} A \left ( \sum_{n=1}^m \varepsilon_n \iota_n z_n , \sum_{k=1}^m \varepsilon_k \iota_k w_k  \right ) \\
    &\leq \frac{1}{2^m}\sum_{(\varepsilon_1, \dots, \varepsilon_m)\in\{-1,1\}^m}
    \|A\|
    \left\|\sum_{n=1}^m\varepsilon_n\iota_nz_n\right\|_{G_m}
    \left\|\sum_{k=1}^m\varepsilon_k\iota_kw_k\right\|_{G_m}\\
    &= \frac{1}{2^m}\sum_{(\varepsilon_1, \dots, \varepsilon_m)\in\{-1,1\}^m}
    \|A\|
    \max_{1\leq n\leq m}\|z_n\|_1
    \max_{1\leq k\leq m}\|w_k\|_1\\
    &\leq \frac{1}{2^m}\sum_{(\varepsilon_1, \dots, \varepsilon_m)\in\{-1,1\}^m}
    \|A\|
    =\|A\| \leq 1.
\end{align*}
Thus
\begin{align*}
    \left | A^\otimes(\sum_{n=1}^m a_n (Q \otimes Q) u_n) \right | & \leq \sum_{n=1}^m |a_n| \frac{1}{d_n^2} \sum_{i,j = 1}^{d_n} |A(Qx_{n,i}, Qx_{n,j})| \\ & = \sum_{n=1}^m |a_n| \frac{1}{d_n^2} \sum_{i,j = 1}^{d_n} |A_n(e_{i}, e_{j})| \\
    & 
     \leq \sum_{n=1}^m |a_n| \frac{1}{d_n^2} \sum_{i,j = 1}^{d_n} \norma{A_n} \norma{e_i}_1 \norma{e_j}_1 \\
    & = \sum_{n=1}^m |a_n|  \norma{A_n} \leq \max_{1 \leq k \leq m} |a_k| \left ( \sum_{n=1}^m  \norma{A_n} \right ) \\
    & \leq \max_{1 \leq k \leq m} |a_k| \leq \left ( \sum_{k=1}^m |a_k|^2  \right )^{1/2}.
\end{align*}
Taking the supremum over all such $A$, we get 
$ \displaystyle  \norma{(Q \otimes Q) u}_\pi \leq \left ( \sum_{k=1}^m |a_k|^2  \right )^{1/2}. $

Combining the four estimates above, we obtain
$$ \left \| (h \otimes h) u \right \|_\pi \leq (K_G + 2\sqrt{2} + 1) \left ( \sum_{n=1}^m |a_n|^2 \right )^{1/2} $$
as claimed.  We now use the construction of Bourgain and Pisier described above. The choices of $W$, $j_W$ and $Q_W$ below are independent of the fixed coefficients $a_1,\ldots,a_m$. Set $B=\ell_\infty^N\oplus_\infty G_m$ and $S=h(E)$. As
$ \displaystyle  \frac{1}{2}\norma{x}\leq \norma{h(x)}\leq \norma{x} $
for every $x\in E$,  $h:E\to S$ is an isomorphism
with $\norma{h^{-1}}\leq 2$. Defining $v:S\to E$ by
$\displaystyle  v=\frac{1}{4}h^{-1}$, we have $\norma{v}\leq 1/2$. Setting
$ N_v=\{(s,-v(s)):s\in S\}$ and
$W=(B\oplus_1 E)/N_v,$
we define the canonical maps $j_W:E\to W$ and
$\widetilde{v}:B\to W$ by
$$
j_W(x)=(0,x)+N_v
\qquad\text{and}\qquad
\widetilde{v}(b)=(b,0)+N_v.
$$
Clearly, $W$ is finite dimensional. Moreover, taking $T$ to be
the identity operator on $W$ in the definition of admissibility,
we see that the diagram
$$
\begin{array}{ccc}
B = \ell_\infty^N\oplus_\infty G_m
& \xrightarrow{\ \widetilde{v}\ } & W \\[4pt]
\rotatebox[origin=c]{90}{\scalebox{1.6}[1]{$\hookrightarrow$}}
& & \Big\uparrow\,{\scriptstyle j_W} \\[4pt]
S = h(E) & \xrightarrow{\ v = \frac{1}{4}h^{-1}\ } & E
\end{array}
$$
is $\frac{1}{2}$-admissible. In particular, $j_W$ is a
$\frac{1}{2}$-admissible linear isometric embedding and
$\widetilde{v}$ is a linear contraction extending $j_W\circ v$.
By the commutativity of the above diagram, for every $x\in E$,
we have
$$
\widetilde{v}(h(x))
=j_W(v(h(x))) =  j_W(\frac{1}{4}h^{-1}(h(x)))
=\frac{1}{4}j_W(x),
$$
and hence $j_W=4\, \widetilde{v}\circ h$. Consequently,
\begin{align*}
    \norma{(j_W\otimes j_W)u}_\pi
    &=16\norma{(\widetilde{v}\otimes\widetilde{v})
    (h\otimes h)u}_\pi \leq 16\norma{\widetilde{v}}^2
    \norma{(h\otimes h)u}_\pi\\
    &\leq 16\norma{(h\otimes h)u}_\pi\leq 16(K_G+2\sqrt{2}+1)
    \left(\sum_{n=1}^m |a_n|^2\right)^{1/2}.
\end{align*}
Thus, the desired estimate holds with
$C=16(K_G+2\sqrt{2}+1)$ for all $a_1, \dots, a_m \in \R$. We now construct a linear contraction $Q_W:W\to G_m$ such that $Q_Wj_W=Q$. Let $P:B\to G_m$ be the canonical projection onto
the second summand and define $R:B\oplus_1 E\to G_m$ by
$$ R(b,x)=\frac{1}{4}P(b)+Qx. $$
Since both $P$ and $Q$ are contractions, we have
$$ \norma{R(b,x)}
\leq \frac{1}{4}\norma{b}+\norma{x}
\leq \norma{(b,x)}_{B\oplus_1 E}
$$
for every $(b,x) \in B \oplus_1 E$,
and hence $\norma{R}\leq 1$. Moreover, given $s\in S$, there
exists $x\in E$ such that $s=h(x)$. Therefore,
\begin{align*}
    R(s,-v(s))
    &=\frac{1}{4}P(s)-Qv(s)=\frac{1}{4}P(h(x))-\frac{1}{4}Qx=\frac{1}{4}Qx-\frac{1}{4}Qx=0.
\end{align*}
Thus, $N_v\subseteq\ker R$, and consequently $R$ induces a
linear contraction $Q_W:W\to G_m$ given by
$$
Q_W((b,x)+N_v)=\frac{1}{4}P(b)+Qx.
$$
In particular, for every $x\in E$, we have
$Q_Wj_W(x)=Q_W((0,x)+N_v)=Qx,$
as desired.

Finally, fix $1\leq n\leq m$. Since $j_W$ is an isometry and
$x_{n,i}\in B_E$ for every $1\leq i\leq d_n$, we have
\begin{align*}
    \norma{(j_W\otimes j_W)u_n}_\pi
    &=\left\|\frac{1}{d_n^2}
    \sum_{i,j=1}^{d_n}h_{ij}^{(n)}
    j_W(x_{n,i})\otimes j_W(x_{n,j})\right\|_\pi\\
    &\leq\frac{1}{d_n^2}
    \sum_{i,j=1}^{d_n}|h_{ij}^{(n)}|
    \norma{j_W(x_{n,i})}\norma{j_W(x_{n,j})}\leq\frac{1}{d_n^2}\sum_{i,j=1}^{d_n}1=1.
\end{align*}
For the reverse inequality, let $A:G_m\times G_m\to\R$ be
the bilinear form defined by
$$
A(y,z)=\sum_{i,j=1}^{d_n}h_{ij}^{(n)}y_n(i)z_n(j),
$$
where $y=(y_1,\dots,y_m)$ and $z=(z_1,\dots,z_m)$ belong
to $G_m$. Since $|h_{ij}^{(n)}|=1$, we have $\norma{A} \leq 1$.  Since $Q_W$ is a contraction and
$Q_W j_W=Q$, we obtain
\begin{align*}
    \norma{(j_W\otimes j_W)u_n}_\pi
    &\geq \norma{(Q_W\otimes Q_W)
    (j_W\otimes j_W)u_n}_\pi =\norma{(Q\otimes Q)u_n}_\pi\\
    &\geq\left|A^\otimes((Q\otimes Q)u_n)\right|=\left|\frac{1}{d_n^2}
    \sum_{i,j=1}^{d_n}h_{ij}^{(n)}
    A(e_{n,i},e_{n,j})\right|\\ &=\frac{1}{d_n^2}
    \sum_{i,j=1}^{d_n}(h_{ij}^{(n)})^2=1,
\end{align*}
and we are done.
\end{proof}

In the proof of Theorem~\ref{teoeesp}, it will be useful to distinguish the spaces to which the vectors $e_{n,i}$ belong. To this end, for
each $m\in\N$, we shall denote by $e_{n,i}^{(m)}$ the $i$-th unit
vector of the $n$-th block of $G_m$, where $1\leq n\leq m$ and $1\leq i\leq d_n$.

\begin{proof}[Proof of Theorem \ref{teoeesp}]
As announced above, we construct an inductive system of finite-dimensional Banach spaces with $\frac{1}{2}$-admissible isometric
embeddings. Its inductive limit $X_0$ therefore has the Schur property by \cite[Theorem~1.6]{bourgainpisier}.
Let $E_1:=G_1=\ell_1^{d_1}$ and let
$\widetilde Q_1\colon E_1\to G_1$ be the identity. For $1\leq i\leq d_1$, set $x_{1,i}^{(1)}=e_{1,i}^{(1)}$. Applying Lemma \ref{lema1} with $m=1$, we obtain a finite-dimensional Banach space $W_1$, a $\frac{1}{2}$-admissible isometric embedding $j_1\colon E_1\to W_1$, and a contraction $Q_1\colon W_1\to G_1$ such that $Q_1j_1=\widetilde Q_1$. In particular, $Q_1(j_1(x_{1,i}^{(1)}))=e_{1,i}^{(1)}$ for every $1\leq i\leq d_1$. Define $$u_1^{(1)} \displaystyle 
=\frac{1}{d_1^2}\sum_{i,j=1}^{d_1}
h_{ij}^{(1)}x_{1,i}^{(1)}\otimes x_{1,j}^{(1)}
\in E_1\otimes E_1.$$
The estimate in Lemma~\ref{lema1} gives $\|a_1(j_1\otimes j_1)u_1^{(1)}\|_\pi\leq C|a_1|$ for every $a_1\in\R$.

Next, set $E_2=W_1\oplus_1\ell_1^{d_2}$ and define $\widetilde Q_2\colon E_2\to G_2=G_1\oplus_\infty\ell_1^{d_2}$ by
$\widetilde Q_2(w,z)=(Q_1w,z).$
Since $Q_1$ is a contraction, we have
$$\norma{\widetilde Q_2(w,z)}
=\max\{\norma{Q_1w},\norma{z}\}
\leq \norma{w}+\norma{z} = \norma{(w,z)}_1,$$ so $\widetilde Q_2$ is a contraction. Set $x_{1,i}^{(2)} = (j_1(x_{1,i}^{(1)}), 0)$ for every $i = 1, \dots, d_1$, and $x_{2,i}^{(2)} = (0,e_i)$ for every $i = 1, \dots, d_2$, where $(e_i)_{i=1}^{d_2}$ denotes the canonical basis of $\ell_1^{d_2}$.  Thus $x_{n,i}^{(2)}\in B_{E_2}$ and $\widetilde Q_2x_{n,i}^{(2)}=e_{n,i}^{(2)}$ for $n=1,2$ and $1\leq i\leq d_n$. Applying Lemma \ref{lema1} with $m=2$, we obtain a finite-dimensional Banach space $W_2$, a $\frac{1}{2}$-admissible isometric embedding $j_2\colon E_2\to W_2$, and a contraction $Q_2\colon W_2\to G_2$
such that $Q_2j_2=\widetilde Q_2$. In particular,
$Q_2j_2(x_{n,i}^{(2)})=e_{n,i}^{(2)}$ for $n=1,2$ and $i = 1, \dots, d_n$. For $n=1,2$, define
$$u_n^{(2)}
=\frac{1}{d_n^2}\sum_{i,j=1}^{d_n}
h_{ij}^{(n)}x_{n,i}^{(2)}\otimes x_{n,j}^{(2)}
\in E_2\otimes E_2.$$
Lemma \ref{lema1} also gives
$$\norma{a_1(j_2\otimes j_2)u_1^{(2)}
      +a_2(j_2\otimes j_2)u_2^{(2)}}
_{W_2\widehat{\otimes}_\pi W_2}
\leq C\bigl(|a_1|^2+|a_2|^2\bigr)^{1/2}$$
for all $a_1,a_2\in\R$, where $C$ denotes the universal constant given by Lemma \ref{lema1}.

Now let $m\geq 3$ and suppose that, for each $1\leq k<m$, we have constructed finite-dimensional Banach spaces $E_k$ and $W_k$, with $E_1=\ell_1^{d_1}$ and $E_k=W_{k-1} \oplus_1 \ell_1^{d_k}$ for $2\leq k<m$, a $\frac{1}{2}$-admissible isometric embedding $j_k\colon E_k\to W_k$, and a contraction $Q_k\colon W_k\to G_k$. Suppose further that, for each $1\leq k<m$, we have chosen
vectors $x_{n,i}^{(k)}\in B_{E_k}$ such that
$Q_kj_k(x_{n,i}^{(k)})=e_{n,i}^{(k)}$ for all
$1\leq n\leq k$ and $1\leq i\leq d_n$, and setting
$$ u_n^{(k)}: =\frac{1}{d_n^2}\sum_{i,j=1}^{d_n}
h_{ij}^{(n)}x_{n,i}^{(k)}\otimes x_{n,j}^{(k)}
\in E_k\otimes E_k,
$$
for each $n=1, \dots, k$, we have
$$ \norma{\sum_{n=1}^k a_n(j_k\otimes j_k)u_n^{(k)}}
_{W_k\widehat{\otimes}_\pi W_k}
\leq C\left(\sum_{n=1}^k |a_n|^2\right)^{1/2}
$$
for all $a_1,\ldots,a_k\in\R$. Moreover, for all $2\leq k<m$, $1\leq n\leq k$ and $1\leq i\leq d_n$, we have
$$ x_{n,i}^{(k)}=
\begin{cases}
(j_{k-1}(x_{n,i}^{(k-1)}),0), & \text{if } n<k,\\
(0,e_i), & \text{if } n=k,
\end{cases} $$
where $(e_i)_{i=1}^{d_k}$ denotes the canonical basis of
$\ell_1^{d_k}$.  To proceed, set $E_m =W_{m-1}\oplus_1\ell_1^{d_m}$
and define $\widetilde Q_m\colon E_m\to
G_m=G_{m-1}\oplus_\infty\ell_1^{d_m}$ by
$\widetilde Q_m(w,z)=(Q_{m-1}w,z)$. As in the second step, $\widetilde Q_m$ is a contraction. 
For $1\leq n\leq m$ and $1\leq i\leq d_n$, set
$$
x_{n,i}^{(m)}=
\begin{cases}
(j_{m-1}(x_{n,i}^{(m-1)}),0), & \text{if } n<m,\\
(0,e_i), & \text{if } n=m,
\end{cases}
$$
where $(e_i)_{i=1}^{d_m}$ denotes the canonical basis of $\ell_1^{d_m}$. Clearly, $x_{n,i}^{(m)}\in B_{E_m}$. By the induction hypothesis, for $1\leq n<m$ and $1\leq i\leq d_n$, we have
$$
\widetilde Q_m x_{n,i}^{(m)}
=(Q_{m-1}j_{m-1}(x_{n,i}^{(m-1)}),0)
=(e_{n,i}^{(m-1)},0)
=e_{n,i}^{(m)},
$$
whereas $\widetilde Q_m x_{m,i}^{(m)}= (0,e_i)=e_{m,i}^{(m)}$ for every $1\leq i\leq d_m$. Applying Lemma~\ref{lema1} again, we obtain a finite-dimensional Banach space $W_m$, a $\frac{1}{2}$-admissible isometric embedding
$j_m\colon E_m\to W_m$, and a contraction $Q_m\colon W_m\to G_m$ such that $Q_mj_m=\widetilde Q_m$. For each $1\leq n\leq m$, define
$$ u_n^{(m)}=\frac{1}{d_n^2}\sum_{i,j=1}^{d_n}
h_{ij}^{(n)}x_{n,i}^{(m)}\otimes x_{n,j}^{(m)}
\in E_m\otimes E_m.
$$
By Lemma~\ref{lema1}, we have
$$\norma{ \sum_{n=1}^m a_n(j_m\otimes j_m)u_n^{(m)} }
_{W_m\widehat{\otimes}_\pi W_m}
\leq C\left(\sum_{n=1}^m |a_n|^2\right)^{1/2} $$
for all $a_1,\ldots,a_m\in\R$.
Moreover, for $1\leq n\leq m$ and $1\leq i\leq d_n$, we have
$$Q_mj_m(x_{n,i}^{(m)})
=\widetilde Q_m x_{n,i}^{(m)}
=e_{n,i}^{(m)},$$
completing the inductive construction. 

For each $m\in\N$, consider the canonical inclusion $i_m\colon W_m\to E_{m+1}=W_m\oplus_1\ell_1^{d_{m+1}}$ given by $i_m(w)=(w,0)$. Since $i_m$ is also a $\frac{1}{2}$-admissible isometric embedding, every map in the
sequence
$$
E_1\xrightarrow{j_1}W_1\xrightarrow{i_1}E_2
\xrightarrow{j_2}W_2\xrightarrow{i_2}E_3
\xrightarrow{j_3}W_3\xrightarrow{i_3}\cdots
$$
is a $\frac{1}{2}$-admissible isometric embedding. As each space is finite-dimensional, the inductive limit $X_0$ of this alternating sequence has the Schur property by \cite[Theorem 1.6]{bourgainpisier}.
Moreover, $X_0$ is separable because the canonical images of the finite-dimensional spaces $W_m$ have dense union in $X_0$. We obtain the desired normalized weakly null sequence in $X_0\widehat{\otimes}_\pi X_0$ by taking the images of the diagonal terms $u_n^{(n)}$. For each $n\in\N$, let $J_n\colon W_n\to X_0$ denote the canonical embedding and set
$$ u_n:=(J_n\otimes J_n)(j_n\otimes j_n)u_n^{(n)}. $$
Observe that, whenever $1\leq n\leq m$, we have
\begin{align*}
(i_m\otimes i_m)(j_m\otimes j_m)u_n^{(m)}
&=(i_m\otimes i_m)\left(
\frac{1}{d_n^2}\sum_{i,j=1}^{d_n}h_{ij}^{(n)}
j_m(x_{n,i}^{(m)})\otimes j_m(x_{n,j}^{(m)})\right)\\
&=\frac{1}{d_n^2}\sum_{i,j=1}^{d_n}h_{ij}^{(n)}
(j_m(x_{n,i}^{(m)}),0)\otimes(j_m(x_{n,j}^{(m)}),0)\\
&=\frac{1}{d_n^2}\sum_{i,j=1}^{d_n}h_{ij}^{(n)}
x_{n,i}^{(m+1)}\otimes x_{n,j}^{(m+1)} =u_n^{(m+1)}.
\end{align*}
By the definition of the inductive limit, we have $J_{m+1}\circ j_{m+1}\circ i_m=J_m$. Thus, whenever $1\leq n\leq m$, we have
\begin{align*}
& (J_{m+1}\otimes J_{m+1})(j_{m+1}\otimes j_{m+1})u_n^{(m+1)}\\
&\quad =(J_{m+1}\otimes J_{m+1})(j_{m+1}\otimes j_{m+1})
(i_m\otimes i_m)(j_m\otimes j_m)u_n^{(m)}\\
&\quad =\big[(J_{m+1}\circ j_{m+1}\circ i_m)
\otimes(J_{m+1}\circ j_{m+1}\circ i_m)\big]
(j_m\otimes j_m)u_n^{(m)}\\
&\quad =(J_m\otimes J_m)(j_m\otimes j_m)u_n^{(m)}.
\end{align*}
Hence the image of $u_n^{(m)}$ in
$X_0\widehat{\otimes}_\pi X_0$ is independent of $m\geq n$ and, by the definition of $u_n$, we have $$(J_m\otimes J_m) (j_m\otimes j_m)u_n^{(m)}=u_n $$ for all $m\geq n$. Now, for every $m\geq 1$ and every $a_1,\dots,a_m\in\R$, we have
\begin{align*}
\norma{\sum_{n=1}^m a_nu_n}_{X_0\widehat{\otimes}_\pi X_0}
&=\norma{\sum_{n=1}^m a_n(J_m\otimes J_m)
(j_m\otimes j_m)u_n^{(m)}}_{X_0\widehat{\otimes}_\pi X_0}\\
&=\norma{(J_m\otimes J_m)\left(
\sum_{n=1}^m a_n(j_m\otimes j_m)u_n^{(m)}
\right)}_{X_0\widehat{\otimes}_\pi X_0}\\
&\leq\norma{\sum_{n=1}^m a_n(j_m\otimes j_m)u_n^{(m)}}
_{W_m\widehat{\otimes}_\pi W_m}\leq C\left(\sum_{n=1}^m |a_n|^2\right)^{1/2}.
\end{align*}
Thus, there exists a bounded linear operator $T\colon\ell_2\to X_0\widehat{\otimes}_\pi X_0$ such that $T(e_n)=u_n$ for every $n\in\N$. Since the canonical basis of $\ell_2$ is weakly null and $T$ is weak-to-weak continuous, it follows that $u_n\cvf 0$ in $X_0\widehat{\otimes}_\pi X_0$.

It remains to show that $\norma{u_n}_\pi=1$ for every $n\in\N$. To see this, fix $n\in\N$. Since $j_n$ and $J_n$ are isometries and $x_{n,i}^{(n)}\in B_{E_n}$ for every $1\leq i\leq d_n$, we have
\begin{align*}
\norma{u_n}_{X_0\widehat{\otimes}_\pi X_0}
&=\norma{(J_n\otimes J_n)(j_n\otimes j_n)u_n^{(n)}}
_{X_0\widehat{\otimes}_\pi X_0}\\
&=\norma{\frac{1}{d_n^2}\sum_{i,j=1}^{d_n}
h_{ij}^{(n)}J_nj_n(x_{n,i}^{(n)})
\otimes J_nj_n(x_{n,j}^{(n)})}
_{X_0\widehat{\otimes}_\pi X_0}\\
&\leq\frac{1}{d_n^2}\sum_{i,j=1}^{d_n}
|h_{ij}^{(n)}|\,
\norma{J_nj_n(x_{n,i}^{(n)})}
\norma{J_nj_n(x_{n,j}^{(n)})}\leq 1.
\end{align*} 
To prove the reverse inequality, notice that since $(J_m(W_m))_m$ is an increasing sequence of subspaces of $X_0$, we have
$$ X_0=\overline{\bigcup_{m=1}^\infty J_m(W_m)}
=\overline{\bigcup_{m=n}^\infty J_m(W_m)}. $$
It follows that $X_0$ can also be viewed as the inductive limit of the system
$$ W_n\xrightarrow{j_{n+1}\circ i_n}W_{n+1}
\xrightarrow{j_{n+2}\circ i_{n+1}}W_{n+2}
\xrightarrow{j_{n+3}\circ i_{n+2}}\cdots, $$
with canonical embeddings $J_m\colon W_m\to X_0$ for $m\geq n$. For each $m\geq n$, let $P_{n,m}\colon G_m\to\ell_1^{d_n}$ denote the canonical projection onto the $n$-th block.
Clearly, $P_{n,m}Q_m$ is a contraction and, for every $w\in W_m$, we have
\begin{align*}
P_{n,m+1}Q_{m+1}j_{m+1}i_m(w)
&=P_{n,m+1}\widetilde Q_{m+1}(w,0)=P_{n,m+1}(Q_mw,0)=P_{n,m}Q_mw.
\end{align*}
Therefore, applying the universal property of inductive limits to the sequence of contractions $(P_{n,m}Q_m)_{m\geq n}$, we obtain a unique contraction $R_n\colon X_0\to\ell_1^{d_n}$ such that $R_n\circ J_m=P_{n,m}Q_m$ for every $m\geq n$. Now, define the bilinear form  $A_n\colon X_0\times X_0\to\R$ by
$$ A_n(x,y)=\sum_{i,j=1}^{d_n} h_{ij}^{(n)}
e_i^*(R_nx) e_j^*(R_ny),$$
where $e_k^*\colon \ell_1^{d_n}\to\R$ denotes the $k$-th coordinate functional. For every $x,y \in X_0$, we have
\begin{align*}
|A_n(x,y)|
&\leq\sum_{i,j=1}^{d_n}|e_i^*(R_nx)||e_j^*(R_ny)| =\left(\sum_{i=1}^{d_n}|e_i^*(R_nx)|\right)
\left(\sum_{j=1}^{d_n}|e_j^*(R_ny)|\right)\\
&=\norma{R_nx}_1\norma{R_ny}_1\leq\norma{x}\norma{y},
\end{align*}
which shows that $\norma{A_n}\leq 1$. Hence, as
$R_n\circ J_n=P_{n,n}Q_n$ and $Q_n\circ j_n=\widetilde Q_n$, we obtain
\begin{align*}
\norma{u_n}_{X_0\widehat{\otimes}_\pi X_0}
&\geq |A_n^\otimes(u_n)|=\left|\frac{1}{d_n^2}\sum_{k,l=1}^{d_n}
h_{kl}^{(n)} A_n\big(J_nj_n(x_{n,k}^{(n)}),
J_nj_n(x_{n,l}^{(n)})\big)\right|\\
&=\left|\frac{1}{d_n^2}\sum_{k,l=1}^{d_n}h_{kl}^{(n)}
\sum_{i,j=1}^{d_n}h_{ij}^{(n)}
e_i^*\big(R_nJ_nj_n(x_{n,k}^{(n)})\big)
e_j^*\big(R_nJ_nj_n(x_{n,l}^{(n)})\big)\right|\\
&=\left|\frac{1}{d_n^2}\sum_{k,l=1}^{d_n}h_{kl}^{(n)}
\sum_{i,j=1}^{d_n}h_{ij}^{(n)}
e_i^*\big(P_{n,n}Q_nj_n(x_{n,k}^{(n)})\big)
e_j^*\big(P_{n,n}Q_nj_n(x_{n,l}^{(n)})\big)\right|\\
&=\left|\frac{1}{d_n^2}\sum_{k,l=1}^{d_n}h_{kl}^{(n)}
\sum_{i,j=1}^{d_n}h_{ij}^{(n)}
e_i^*\big(P_{n,n}\widetilde Q_n(x_{n,k}^{(n)})\big)
e_j^*\big(P_{n,n}\widetilde Q_n(x_{n,l}^{(n)})\big)\right|\\
&=\left|\frac{1}{d_n^2}\sum_{k,l=1}^{d_n}h_{kl}^{(n)}
\sum_{i,j=1}^{d_n}h_{ij}^{(n)}
e_i^*\big(P_{n,n}(e_{n,k})\big)
e_j^*\big(P_{n,n}(e_{n,l})\big)\right|\\
&=\left|\frac{1}{d_n^2}\sum_{k,l=1}^{d_n}h_{kl}^{(n)}
\sum_{i,j=1}^{d_n}h_{ij}^{(n)}e_i^*(e_k)e_j^*(e_l)\right| =\frac{1}{d_n^2}\sum_{k,l=1}^{d_n}(h_{kl}^{(n)})^2 =1.
\end{align*}
Therefore, $(u_n)_n$ is a normalized weakly null sequence in $X_0\widehat{\otimes}_\pi X_0$, as claimed.
\end{proof}

We now extend Theorem~\ref{teoeesp} to complex Banach spaces using the Bochnak complexification of real Banach spaces. Given a real Banach space $X$, we denote by $X_{\mathbb{C}}$ its Bochnak complexification, that is, the complex vector space $X+iX$ endowed with the norm
$$ \norma{x+iy}_{X_{\mathbb{C}}} =\norma{x\otimes e_1+y\otimes e_2}_{X\widehat{\otimes}_\pi\ell_2^2}, $$
where $e_1$ and $e_2$ denote the canonical unit vectors of the real Euclidean space $\ell_2^2$ (see \cite[p. 108]{vanzyl}). Notice that $\max\{\|x\|,\|y\|\}\leq\|x+iy\|_{X_{\mathbb C}}\leq\|x\|+\|y\|$. In particular, $X$ embeds isometrically in $X_{\mathbb C}$, and separability passes from $X$ to $X_{\mathbb C}$.

We include a short proof of the following elementary fact.

\begin{lemma} \label{lemacomplexo}
A real Banach space $X$ has the Schur property if and only if its Bochnak complexification $X_{\mathbb{C}}$ has the Schur property.
\end{lemma}

\begin{proof}
Suppose first that $X$ has the Schur property and let
$(x_n+iy_n)_n$ be a weakly null sequence in $X_{\mathbb{C}}$. Let $x^*\in X^*$ and denote by $x^*_{\mathbb{C}}$ its complexification. Since $x^*_{\mathbb{C}}\in(X_{\mathbb{C}})^*$ and $(x_n+iy_n)_n$ is weakly null in $X_{\mathbb{C}}$, we have
$$ |x^*(x_n)|^2+|x^*(y_n)|^2 =|x^*(x_n)+ix^*(y_n)|^2
=|x^*_{\mathbb{C}}(x_n+iy_n)|^2 \longrightarrow 0. $$
Consequently, $x^*(x_n)\to 0$ and $x^*(y_n)\to 0$.
Since $x^*\in X^*$ was arbitrary, both $(x_n)_n$ and
$(y_n)_n$ are weakly null in $X$. By the Schur property of $X$, it follows that
$$ \norma{x_n+iy_n}_{X_{\mathbb{C}}} = \norma{x_n\otimes e_1 + y_n \otimes e_2}_{X \widehat{\otimes}_\pi \ell^{d_2}_2}
\leq\norma{x_n}+\norma{y_n}\longrightarrow 0.
$$

Conversely, every weakly null sequence in $X$ remains weakly null in $X_{\mathbb{C}}$, since the real and imaginary parts of the restriction of any functional in $(X_{\mathbb{C}})^*$ to $X$ belong to $X^*$. Hence, if $X_{\mathbb{C}}$ has the Schur property, so does $X$.
\end{proof}

Let $(X_0)_{\mathbb{C}}$ be the Bochnak complexification of the real Banach space $X_0$ constructed above. Then
$(X_0)_{\mathbb{C}}$ is separable and, by Lemma \ref{lemacomplexo}, it has the Schur property. Moreover, by \cite[Theorem~3.2]{vanzyl}, the spaces $ (X_0)_{\mathbb{C}}\widehat{\otimes}_{\pi}
(X_0)_{\mathbb{C}}$ and $(X_0\widehat{\otimes}_{\pi}X_0)_{\mathbb{C}}$
are isometrically isomorphic. Since
$X_0\widehat{\otimes}_{\pi}X_0$ fails the Schur property, another application of Lemma \ref{lemacomplexo} shows that
$(X_0\widehat{\otimes}_\pi X_0)_{\mathbb{C}}$ also fails the Schur property, and so does
$(X_0)_{\mathbb{C}}\widehat{\otimes}_\pi(X_0)_{\mathbb{C}}$.

\smallskip

We conclude this section with an application of Theorem \ref{teoeesp} to the theory of hyper-ideals of multilinear operators, the conjecture posed by Botelho and Torres in \cite[Open Question~2]{botelhotorres}. Recall from \cite[Definition 4.5]{botelhotorres} that a sequence $((x_n^1,\ldots,x_n^m))_{n}$ in $X_1\times\cdots\times X_m$
is said to converge multilinearly to $(x^1,\ldots,x^m)$ if
$$A(x_n^1,\ldots,x_n^m)\longrightarrow A(x^1,\ldots,x^m) $$
for every  continuous $m$-linear form $A: X_1\times\cdots\times X_m \to \K$. A continuous $m$-linear operator $A: X_1 \times \cdots \times X_m \to Y$ is said to be {\bf multilinearly sequentially continuous} if
$$ \norma{A(x_n^1,\ldots,x_n^m)-A(x^1,\ldots,x^m)}
\longrightarrow 0 $$
whenever $((x_n^1,\ldots,x_n^m))_{n}$ converges multilinearly to $(x^1,\ldots,x^m)$. The class of all such operators is denoted by $\mathcal{L}_{\rm msc}$.
Let $\mathcal{CC}$ denote the ideal of completely continuous linear operators, which take weakly convergent sequences to norm convergent sequences. The class $\mathcal{CC}\circ\mathcal L$ consists of all compositions $T\circ B$ with $B$ continuous and multilinear and $T\in\mathcal{CC}$. In \cite[Theorem~4.8]{botelhotorres}, Botelho and
Torres proved that
$ \mathcal{CC}\circ\mathcal{L}\subseteq\mathcal{L}_{\rm msc} $ for every $m\geq1$. We now show that equality can fail for $m=2$.

\begin{corollary} \label{corgeraldo}
The inclusion $ \mathcal{CC} \circ\mathcal{L}\subseteq\mathcal{L}_{\rm msc}$
is strict.
\end{corollary}

\begin{proof} Let $X$ be a real or complex Banach space with the Schur property such that $X\widehat{\otimes}_\pi X$ fails the
Schur property and consider the continuous bilinear operator 
$$ A\colon X\times X\longrightarrow
X\widehat{\otimes}_\pi X,\qquad A(x,y)=x\otimes y. $$ We first show that $A$ is multilinearly sequentially continuous. To this end, let $((x_n,y_n))_{n}$ be a sequence in $X\times X$ converging multilinearly to $(x,y)$. Thus, $ x_n\otimes y_n-x\otimes y\cvf0$ in $X\widehat{\otimes}_\pi X.$ Since $\|\cdot\|_\varepsilon\leq\|\cdot\|_\pi$, the canonical operator from $X\widehat{\otimes}_\pi X$ into
$X\widehat{\otimes}_\varepsilon X$ is continuous. The latter space has the Schur property by \cite[Proposition 4.1]{botelhorueda}, and hence
$$ \norma{x_n\otimes y_n-x\otimes y}_\varepsilon\longrightarrow 0.$$
By \cite[Theorem 2.1]{fernandezunzueta}, the projective and injective tensor norms induce equivalent metrics on the set of elementary tensors in $X\otimes X$. Consequently,
$$ \norma{A(x_n,y_n)-A(x,y)}_\pi
=\norma{x_n\otimes y_n-x\otimes y}_\pi
\longrightarrow 0,$$
which shows that $A$ is multilinearly sequentially continuous.

Finally, suppose that $A\in\mathcal{CC}\circ\mathcal{L}$. Then there exist a Banach space $Y$, a continuous bilinear operator $B: X \times X \to Y$, and a completely continuous operator $T: Y \to
X\widehat{\otimes}_\pi X$ such that $A = T \circ B$. By uniqueness of the linearization, $\operatorname{Id}_{X\widehat{\otimes}_\pi X} =A^\otimes=T\circ B^\otimes$
is completely continuous, contradicting the fact that $X\widehat{\otimes}_\pi X$ fails the Schur property.
\end{proof}

\par\bigskip
\noindent\textbf{Declaration on the use of generative AI.}  In the construction of the counterexample in the setting of Banach spaces (Lemma \ref{lema1} and Theorem \ref{teoeesp}), the author used ChatGPT to adapt the construction of Bourgain and Pisier \cite{bourgainpisier} to the problem addressed in this paper. All other results presented in this paper were obtained by the author without the assistance of AI in their development. ChatGPT was also used to assist in checking the mathematical arguments and improving the grammar and readability of the entire manuscript. The author carefully reviewed and verified all the arguments and takes full responsibility for the content of this paper.


\par\medskip

\noindent\textbf{Funding.} The research of Vinícius Miranda is supported by FAPESP (Grants 2025/08630-0 and 2023/12916-1), and Fapemig (Grant APQ-02622-26).

\noindent\begin{minipage}{\linewidth}
	\textsc{Vinícius Miranda}\\
	Departamento de Matemática\\ Instituto de Ciências Matemáticas e de Computação\\
	Universidade de São Paulo\\
    13566-590 -- São Carlos -- SP -- Brazil\\
	\textit{Email:} viniciusmiranda@icmc.usp.br
\end{minipage}

\end{document}